\documentclass[11pt]{article}
\usepackage[T1]{fontenc}
\usepackage{lmodern}
\usepackage{amsmath,amssymb,amsthm}
\usepackage[margin=1in]{geometry}
\usepackage{microtype}
\usepackage[numbers,sort&compress]{natbib}
\usepackage{authblk}
\usepackage{tikz}
\usepackage{placeins}
\usetikzlibrary{arrows.meta,calc}
\usepackage[colorlinks=true,linkcolor=blue!55!black,citecolor=blue!55!black,urlcolor=blue!55!black]{hyperref}
\newtheorem{theorem}{Theorem}[section]
\newtheorem{lemma}[theorem]{Lemma}
\newtheorem{observation}[theorem]{Observation}
\newtheorem{proposition}[theorem]{Proposition}
\newcommand{\gp}{\gamma_P}
\newcommand{\cart}{\mathbin{\square}}
\DeclareMathOperator{\Sub}{Sub}
\DeclareMathOperator{\spark}{spark}
\title{\bf No constant-factor Vizing inequality for power domination}
\author{\bf Changhong Lu\thanks{Email: chlu@math.ecnu.edu.cn}}
\author{\bf Yuhan Ma\thanks{Email: kid4068@163.com.}}
\author{\bf Qingjie Ye\thanks{Corresponding author. Email: qjye@math.ecnu.edu.cn.}}
\affil{\footnotesize School of Mathematical Sciences, Key Laboratory of MEA (Ministry of Education), Shanghai Key Laboratory of PMMP, and Nantong Institute for Applied Mathematics and Artificial Intelligence, East China Normal University, Shanghai 200241, China}
\date{}
\begin{document}
\maketitle

\begin{abstract}
A power dominating set of a graph $G$ is a vertex set from which all vertices can be observed by first observing its closed neighborhood and then repeatedly allowing an observed vertex with exactly one unobserved neighbor to observe that neighbor. The minimum cardinality of such a set is the power domination number $\gamma_P(G)$. Koh and Soh [\emph{AKCE Int. J. Graphs Comb.} \textbf{13} (2016), 22--30] conjectured that $\gamma_P(G\cart H)\ge\gamma_P(G)\gamma_P(H)$ for connected graphs $G$ and $H$, where $\cart$ denotes the Cartesian product. We disprove this conjecture and show that even a positive constant multiple of the proposed lower bound fails. Specifically, for every $c>0$, we construct connected bipartite graphs $G,H$ such that $H$ has maximum degree three and $\gamma_P(G\cart H)<c\,\gamma_P(G)\gamma_P(H)$. Both $\gamma_P(G)$ and $\gamma_P(H)$ can be made arbitrarily large.
\end{abstract}


\section{Introduction}

We study how the power domination number of a Cartesian product compares with those of its factors. Power domination was introduced as a model for monitoring electric power networks~\cite{haynes2002} and combines an initial domination step with repeated zero-forcing propagation.

Throughout this paper all graphs are finite, simple, undirected and nonempty. Starting from a set $D\subseteq V(G)$, the power domination process first observes its closed neighborhood $N_G[D]$, consisting of $D$ and all vertices adjacent to a vertex of $D$. Subsequently, an observed vertex with exactly one unobserved neighbor may \emph{force} that neighbor to become observed. The set $D$ is a \emph{power dominating set}, abbreviated PDS, if repeated application of this rule observes all vertices. The minimum cardinality of a PDS is the \emph{power domination number} $\gp(G)$.

The \emph{zero forcing process} uses the same forcing rule but starts with only a chosen set $B$ observed. If this process observes all vertices, then $B$ is a \emph{zero forcing set}. Its minimum cardinality is the \emph{zero forcing number} $Z(G)$. Thus $D$ is a PDS if and only if $N_G[D]$ is a zero forcing set.

A \emph{dominating set} of $G$ is a set $D$ with $N_G[D]=V(G)$, and its minimum cardinality is the \emph{domination number} $\gamma(G)$. Every dominating set and every zero forcing set is a PDS, so $\gp(G)\leq\min\{\gamma(G),Z(G)\}$.

Power domination has been extensively studied, including upper bounds in terms of graph order~\cite{zhaokangchang2006} and bounds for graph products~\cite{dorbec2008,benson2018}. The \emph{Cartesian product} $G\cart H$ has vertex set $V(G)\times V(H)$. Vertices $(g,h)$ and $(g',h')$ are adjacent if $g=g'$ and $hh'\in E(H)$, or if $h=h'$ and $gg'\in E(G)$.

For ordinary domination, Vizing's conjecture~\cite{vizing1963,vizing1968} asserts that $\gamma(G\cart H)\ge\gamma(G)\gamma(H)$ for all graphs $G,H$. Clark and Suen~\cite{clarksuen2000} proved the universal bound $\gamma(G\cart H)\ge(1/2)\gamma(G)\gamma(H)$. Steiner~\cite{steiner2026} first improved the coefficient of $\gamma(G)\gamma(H)$ in this bound to $(5+\sqrt{73})/24\approx 0.5643$, and Aliabadi and Krop~\cite{aliabadikrop2026} subsequently raised it to $2/3$.

For power domination, Koh and Soh~\cite{kohsoh2016} conjectured that the analogous inequality holds for every pair of connected graphs $G$ and $H$:
\[
 \gp(G\cart H)\ge\gp(G)\gp(H).
\]
Anderson and Kuenzel~\cite{andersonkuenzel2022} proved this inequality for two trees $T_1,T_2$ with $\gp(T_i)=\gamma(T_i)$ for $i=1,2$. Anderson et al.~\cite{andersonkuenzelschuerger} extended the result to all pairs of trees.

The positive constant bounds for ordinary domination suggest a weaker question: does there exist a constant $c>0$ such that $\gp(G\cart H)\ge c\,\gp(G)\gp(H)$ for all connected $G,H$? To formulate this question, define
\[
c_P=\inf_{G,H}\frac{\gp(G\cart H)}{\gp(G)\gp(H)},
\]
where the infimum is taken over connected graphs $G$ and $H$. Our main result answers this question negatively, even under additional restrictions on the factors.

\begin{theorem}\label{thm:main}
For every integer $t\geq3$, there exist graphs $G_t$ and $H_t$ such that
\[
0<\frac{\gp(G_t\cart H_t)}{\gp(G_t)\gp(H_t)}<\frac{20}{t}.
\]
Moreover, $G_t$ and $H_t$ can be chosen to be connected and bipartite with $\Delta(H_t)=3$, where $\Delta$ denotes the maximum degree. In particular, $c_P=0$, and the infimum remains zero under these restrictions.
\end{theorem}

In Section~\ref{sec:gadget}, given a suitable graph $H$, we construct a graph $G$ and give an upper bound on $\gp(G\cart H)$. In Section~\ref{sec:subdivision}, we form $H_t$ by subdividing each edge of a connected cubic graph of girth $t$ once, and then apply the construction of Section~\ref{sec:gadget} to $H_t$ to obtain $G_t$. The resulting graphs satisfy $\gp(G_t)=t$ and $\gp(H_t)\geq\lceil(t+2)/4\rceil$. We then show that their product ratio is less than $20/t$, completing the proof of Theorem~\ref{thm:main}.

\section{A general construction}\label{sec:gadget}

Fast and Hicks~\cite{fasthicks2018} introduced \emph{forts} in the study of zero forcing. A nonempty set $F\subseteq V(G)$ is a \emph{fort} if every vertex outside $F$ has either zero or at least two neighbors in $F$. If all vertices of $F$ are unobserved, no force can enter $F$ because each outside vertex adjacent to it has at least two unobserved neighbors in $F$.

By Brimkov et al.~\cite{Brimkov2019}, a set is a zero forcing set if and only if it meets every fort. Starting from $D$, power domination first observes $N_G[D]$. This set meets a fort $F$ exactly when $D$ meets $N_G[F]$, the \emph{fort neighborhood} of $F$. Together with the zero forcing criterion, this gives the following characterization of power dominating sets.

\begin{lemma}[Bozeman et al.~{\cite{Bozeman2019}}]\label{lem:fort}
Let $G$ be a graph and $D\subseteq V(G)$. Then $D$ is a PDS if and only if $D\cap N_G[F]\ne\varnothing$ for every fort $F$ of $G$.
\end{lemma}

The \emph{spark} of a graph $G$ admits the following characterization~\cite{deaett2023spark}, which we use as its definition:
\[
\spark(G)=\min\{|F|:F\text{ is a nonempty fort of }G\}.
\]
Since $V(G)$ is a fort, $1\leq\spark(G)\leq |V(G)|$.

We construct a family for which the product ratio tends to zero. Let $H$ be a connected graph and fix an integer $1\leq k\leq |V(H)|$. For a positive integer $m$, write $[m]=\{1,\ldots,m\}$, and let $\binom{V(H)}{k}$ denote the family of all $k$-element subsets of $V(H)$. Set $r=k+3$. We construct a connected bipartite graph $G=G(H,k)$ as follows.

\begin{figure}[!htb]
\centering
\begin{tikzpicture}[font=\small,vertex/.style={circle,draw,fill=white,inner sep=2pt},group/.style={draw,rounded corners=2pt,fill=gray!7,inner sep=6pt}]
\node[vertex] (z) at (0,2) {$z$};
\node[group] (leaves) at (-5,0) {$\ell_1,\ldots,\ell_r$};
\node[group] (otheru) at (-2.6,0) {$u_s,\ s\ne i$};
\node[vertex] (ui) at (0,0) {$u_i$};
\node[group] (outside) at (2.7,0) {$v_h,\ h\notin T$};
\node[group] (inside) at (5.2,0) {$v_h,\ h\in T$};
\node[group,fill=blue!7] (twins) at (1.35,-1.6) {$W_{i,T}$};
\foreach \v in {leaves,otheru,ui,outside,inside} \draw (z)--(\v);
\draw[thick] (ui)--(twins)--(outside);
\end{tikzpicture}
\caption{The construction of $G(H,k)$, showing one block $W_{i,T}$. Boxes represent independent sets, and lines to boxes represent all corresponding edges.}
\label{fig:gadget}
\end{figure}
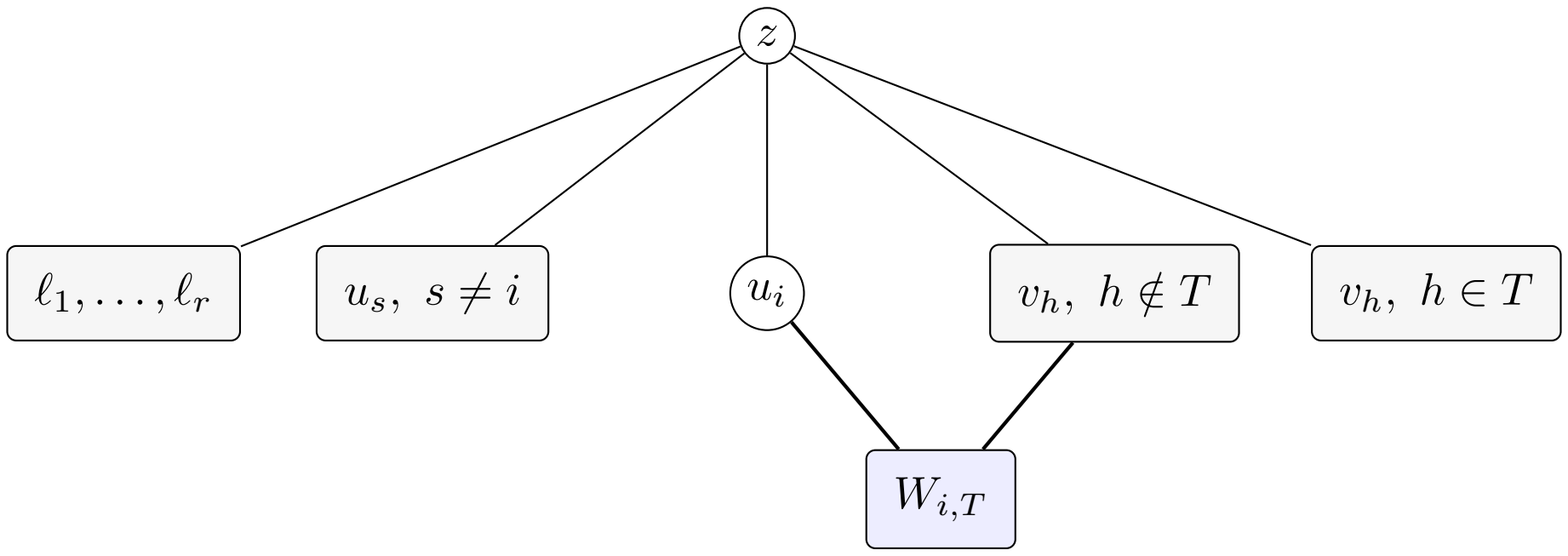

For each $i\in[k]$ and $T\in\binom{V(H)}{k}$, let $W_{i,T}=\{w_{i,T,1},\ldots,w_{i,T,r}\}$. The unions below range over these pairs. Use distinct vertices for all labels and set $V(G)=A\sqcup B$, where
\[
A = \{z\}\cup\bigcup_{i,T}W_{i,T}, \quad B = \{v_h:h\in V(H)\}\cup\{u_i:i\in[k]\}\cup\{\ell_j:j\in[r]\}.
\]
The edge set is
\[
E(G) = \{zx:x\in B\}\cup\bigcup_{i,T}\{u_iw:w\in W_{i,T}\}\cup\bigcup_{i,T}\{v_hw:w\in W_{i,T},\ h\in V(H)\setminus T\}.
\]
Figure~\ref{fig:gadget} shows the star centered at $z$ and the edges incident with one block $W_{i,T}$.

\begin{proposition}\label{prop:unique}
The unique minimum PDS of $G$ is $U=\{z,u_1,\ldots,u_k\}$, so $\gp(G)=k+1$.
\end{proposition}
\begin{proof}
The vertex $z$ dominates $B$, and $u_i$ dominates $W_{i,T}$ for every pair $(i,T)$, so $U$ is a dominating set of size $k+1$. It suffices to show that every PDS $D$ with $|D|\leq k+1$ equals $U$.

Let $D$ be such a PDS. For any distinct $x,y\in V(G)\setminus D$ with equal open neighborhoods $N_G(x)=N_G(y)$, the set $F=\{x,y\}$ is a fort, since each vertex outside $F$ is adjacent to both $x,y$ or to neither. Since $D\cap F=\varnothing$, Lemma~\ref{lem:fort} gives $D\cap N_G(x)=D\cap N_G[F]\ne\varnothing$. Set $L=\{\ell_j:j\in[r]\}$. Since $|L\setminus D|\geq r-|D|\geq 2$, choose distinct $x,y\in L\setminus D$. Then $N_G(x)=N_G(y)=\{z\}$, so $D\cap\{z\}\ne\varnothing$ and hence $z\in D$.

Suppose that $u_i\notin D$ for some $i\in[k]$. Let $I_D=\{h\in V(H):v_h\in D\}$. Since $z\in D$, we have $|I_D|\leq |D|-1\leq k\leq |V(H)|$. Choose a $k$-element set $T\subseteq V(H)$ with $I_D\subseteq T$. Since $|W_{i,T}|=r$, we have $|W_{i,T}\setminus D|\geq r-|D|\geq 2$. Choose distinct $x,y\in W_{i,T}\setminus D$. Then $N_G(x)=N_G(y)=\{u_i\}\cup\{v_h:h\in V(H)\setminus T\}$. Since $u_i\notin D$ and $I_D\subseteq T$, we have $D\cap N_G(x)=D\cap\{u_i\}=\varnothing$, contradicting $D\cap N_G(x)\ne\varnothing$ by Lemma~\ref{lem:fort}. Therefore $u_i\in D$ for every $i\in[k]$. Now $U\subseteq D$ and $|D|\leq |U|$ give $D=U$.
\end{proof}

Having determined $\gp(G)$, we now bound $\gp(G\cart H)$ by constructing a PDS of the product.

\begin{proposition}\label{prop:product}
For $G=G(H,k)$ as above with $k<\spark(H)$, the set
\[
 S=(\{z\}\times V(H))\cup\{(v_h,h):h\in V(H)\}
\]
is a PDS of $G\cart H$. In particular, $\gp(G\cart H)\le2|V(H)|$.
\end{proposition}
\begin{proof}
For each $h\in V(H)$, the vertex $(z,h)\in S$ initially observes all of $(\{z\}\cup N_G(z))\times\{h\}$. If $w\in W_{i,T}$, the only possible neighbor of $(w,h)$ in $S$ is $(v_h,h)$, and the two vertices are adjacent exactly when $h\notin T$. Thus the set $R_S$ of vertices left unobserved after the initial step is given by
\[
R_S=V(G\cart H)\setminus N_{G\cart H}[S]=\bigcup_{i,T}(W_{i,T}\times T),
\]
where the union ranges over $i\in[k]$ and $T\in\binom{V(H)}{k}$.

Suppose that $S$ is not a PDS. By Lemma~\ref{lem:fort}, there is a fort $F$ of $G\cart H$ with $S\cap N_{G\cart H}[F]=\varnothing$. Hence $F\subseteq R_S$, so there are $i,T$ and $w\in W_{i,T}$ such that $F_w=\{h\in V(H):(w,h)\in F\}$ is a nonempty subset of $T$.

For any $h\in V(H)\setminus F_w$, every neighbor of $(w,h)$ outside $\{w\}\times V(H)$ has the form $(x,h)$ with $x\in N_G(w)\subseteq N_G(z)$, so it lies outside $F$. Thus $|N_H(h)\cap F_w|=|N_{G\cart H}((w,h))\cap F|$. As $(w,h)\notin F$ and $F$ is a fort, this number is zero or at least two. Therefore $F_w$ is a fort of $H$, contradicting $|F_w|\leq |T|=k<\spark(H)$. Thus $S$ is a PDS. Its two parts are disjoint and each has size $|V(H)|$, so $\gp(G\cart H)\leq 2|V(H)|$.
\end{proof}

For $1\le k<\spark(H)$, Propositions~\ref{prop:unique} and~\ref{prop:product} give
\[
\frac{\gp(G\cart H)} {\gp(G)\gp(H)} \le \frac{2|V(H)|}{(k+1)\gp(H)}.
\]
We therefore take $k=\spark(H)-1$ and seek a family of connected graphs $H$ with $\spark(H)\to\infty$ and $\gp(H)/|V(H)|$ bounded away from zero.

\section{Proof of the main theorem}\label{sec:subdivision}

To obtain graphs of large spark, we use edge subdivision to relate the size of a smallest fort to the length of a shortest cycle. For a graph $X$, write $\Sub(X)$ for the graph obtained by replacing each edge $e=uv$ with the two-edge path $u-s_e-v$, where $s_e$ is a new vertex. Its bipartition has parts $V(X)$ and $\{s_e:e\in E(X)\}$. We observe that the subdivision vertices corresponding to a cycle in $X$ form a fort in $\Sub(X)$.

\begin{observation}\label{obs:cycle-fort}
Let $Q$ be a cycle in a graph $X$. Then $F_Q=\{s_e:e\in E(Q)\}$ is a fort of $\Sub(X)$.
\end{observation}
\begin{proof}
In $\Sub(X)$, each vertex of $Q$ has exactly two neighbors in $F_Q$, one for each of its incident edges on $Q$. Every other vertex outside $F_Q$ has no neighbors in $F_Q$. Thus $F_Q$ is a fort.
\end{proof}

\begin{figure}[!htb]
\centering
\begin{tikzpicture}[font=\small,original/.style={circle,draw,fill=black,inner sep=2.3pt},subdivision/.style={rectangle,draw,fill=white,inner sep=2.5pt},fort/.style={subdivision,fill=blue!30},>=Stealth]
\begin{scope}[xshift=-3.4cm]
\node[original,label=above:$a$] (a) at (0,2.1) {};
\node[original,label=below left:$b$] (b) at (-1.7,-.7) {};
\node[original,label=below right:$c$] (c) at (1.7,-.7) {};
\node[original,label=right:$d$] (d) at (0,.35) {};
\foreach \u/\v in {a/b,a/c,b/c,a/d,b/d,c/d} \draw (\u)--(\v);
\node at (0,-1.35) {$X=K_4$};
\end{scope}
\draw[->,thick] (-.9,.55)--(.9,.55);
\node[above] at (0,.94) {subdivide};
\node[above] at (0,.55) {each~edge};
\begin{scope}[xshift=3.4cm]
\node[original,label=above:$a$] (a) at (0,2.1) {};
\node[original,label=below left:$b$] (b) at (-1.7,-.7) {};
\node[original,label=below right:$c$] (c) at (1.7,-.7) {};
\node[original,label=right:$d$] (d) at (0,.35) {};
\foreach \u/\v in {a/b,a/c,b/c,a/d,b/d,c/d} \draw (\u)--(\v);
\node[fort,label=left:$s_{ab}$] at ($(a)!.5!(b)$) {};
\node[fort,label=right:$s_{ac}$] at ($(a)!.5!(c)$) {};
\node[fort,label=below:$s_{bc}$] at ($(b)!.5!(c)$) {};
\foreach \u/\v in {a/d,b/d,c/d} \node[subdivision] at ($(\u)!.5!(\v)$) {};
\node at (0,-1.35) {$H=\Sub(K_4)$};
\end{scope}
\end{tikzpicture}
\caption{Original vertices are circles and subdivision vertices are squares. The three shaded squares are the subdivision vertices of the triangle edges $ab$, $bc$, and $ca$ in $K_4$. They form a fort in $\Sub(K_4)$.}
\label{fig:subdivision}
\end{figure}
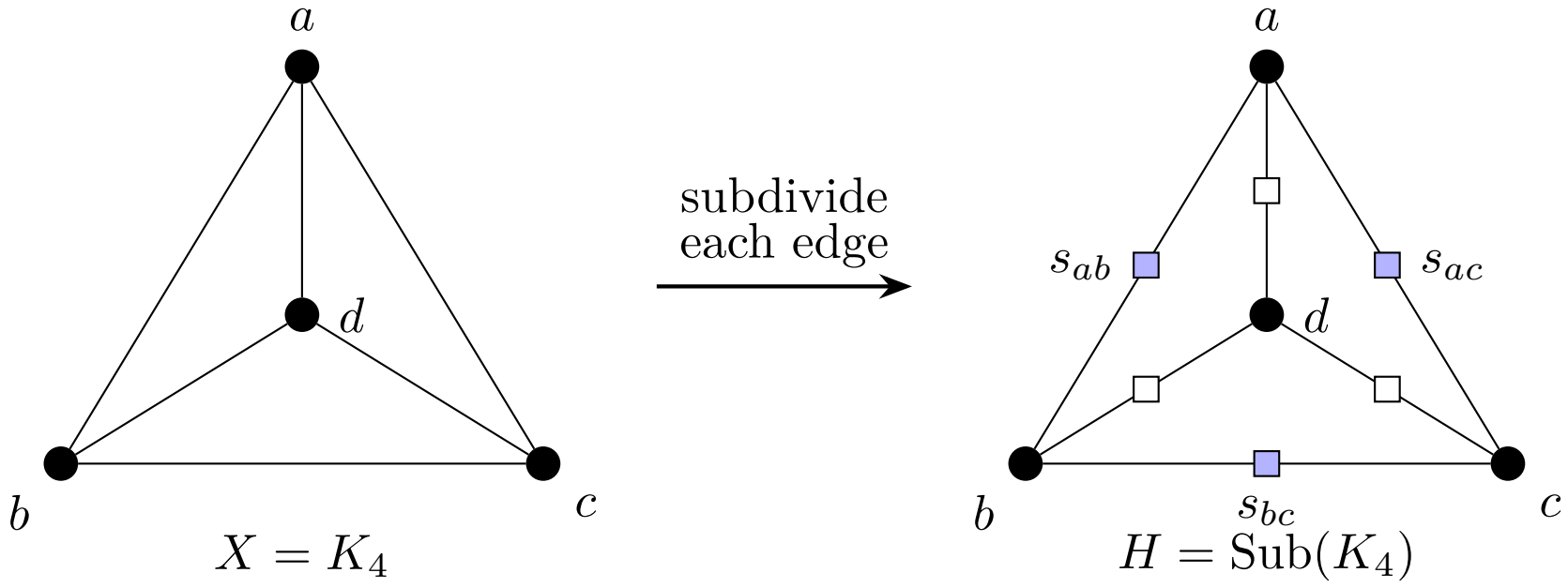

Figure~\ref{fig:subdivision} illustrates Observation~\ref{obs:cycle-fort} for the triangle $abc$ in $K_4$, with the three vertices of $F_Q$ shaded.

\FloatBarrier

A shortest cycle thus gives an upper bound on $\spark(\Sub(X))$. For the matching lower bound, we find a cycle in $X$ of length at most the size of a given fort of $\Sub(X)$.

\begin{lemma}\label{lem:girth-fort}
If $X$ has girth $g$ and minimum degree $\delta(X)\ge 2$, then $\spark(\Sub(X))=g$.
\end{lemma}
\begin{proof}
Applying Observation~\ref{obs:cycle-fort} to a shortest cycle in $X$ gives a fort of $\Sub(X)$ of size $g$, so $\spark(\Sub(X))\le g$.

For the reverse inequality, let $F$ be a fort of $\Sub(X)$, and write
\[
F_V=F\cap V(X),\qquad F_E=\{e\in E(X):s_e\in F\}.
\]
Thus $F_V$ consists of the original vertices in $F$, while $F_E$ consists of the edges whose subdivision vertices lie in $F$, and $|F|=|F_V|+|F_E|$. Consider the spanning subgraph $J$ of $X$ with edge set $E(J)=E(X[F_V])\cup F_E$, where $X[F_V]$ is the subgraph of $X$ induced by $F_V$. Write $d_Y(v)$ for the degree of $v$ in a graph $Y$. We determine the possible values of $d_J(v)$ in two cases.

\noindent\textbf{Case 1.} $v\in F_V$. Consider any edge $e=vu\in E(X)$. If $u\in F_V$, then $e\in E(X[F_V])\subseteq E(J)$. If $u\notin F_V$, then $e\in F_E\subseteq E(J)$. Indeed, otherwise $s_e\notin F$ would have $v$ as its unique neighbor in $F$, contradicting that $F$ is a fort. Thus every edge of $X$ incident with $v$ belongs to $J$, so $d_J(v)=d_X(v)\geq 2$.

\noindent\textbf{Case 2.} $v\in V(X)\setminus F_V$. No edge of $E(X[F_V])$ is incident with $v$, so the edges of $J$ incident with $v$ are precisely the edges of $F_E$ incident with $v$. In $\Sub(X)$, the neighbors of $v$ are the subdivision vertices of the edges of $X$ incident with $v$, so $d_J(v)=|N_{\Sub(X)}(v)\cap F|$. Since $v\notin F$ and $F$ is a fort, we have $d_J(v)=0$ or $d_J(v)\geq 2$.

Consequently, every nonisolated vertex of $J$ has degree at least two. Moreover, $J$ has at least one edge. Indeed, this is immediate if $F_E\ne\varnothing$; otherwise $F\ne\varnothing$ implies $F_V\ne\varnothing$, and Case~1 provides a vertex of degree at least two in $J$. Hence $J$ has a nontrivial component, which has minimum degree at least two and therefore contains a cycle $Q$.

Every edge of $E(Q)\setminus F_E$ lies in $E(X[F_V])$ and thus has both endpoints in $V(Q)\cap F_V$. Consider the set of vertex--edge incidences
\[
\mathcal I=\{(v,e):v\in V(Q)\cap F_V,\ e\in E(Q)\setminus F_E,\ v\text{ is an endpoint of }e\}.
\]
Each edge in $E(Q)\setminus F_E$ contributes exactly two pairs to $\mathcal I$, so $|\mathcal I|=2|E(Q)\setminus F_E|$. Each vertex in $V(Q)\cap F_V$ contributes at most two pairs, since it is incident with exactly two edges of $Q$. Thus $|\mathcal I|\leq 2|V(Q)\cap F_V|$, giving $|E(Q)\setminus F_E|\leq |V(Q)\cap F_V|\leq |F_V|$. It follows that
\[
g\le |E(Q)|=|E(Q)\cap F_E|+|E(Q)\setminus F_E|\le |F_E|+|F_V|=|F|.
\]
Since $F$ was arbitrary, we have $\spark(\Sub(X))\ge g$. Together with the upper bound, this gives $\spark(\Sub(X))=g$.
\end{proof}

We now take $X$ to be connected and cubic. Its subdivision $H=\Sub(X)$ is connected and bipartite with $\Delta(H)=3$, and the next lemma shows that $\gp(H)$ is at least a fixed positive fraction of $|V(H)|$.

\begin{lemma}\label{lem:sub-lower}
If $X$ is a connected cubic graph of order $n$ and $H=\Sub(X)$, then
\[
|V(H)|=\frac{5n}{2}, \qquad \gp(H)\ge\left\lceil\frac{n+2}{4}\right\rceil.
\]
\end{lemma}
\begin{proof}
Since $X$ is cubic, it has $3n/2$ edges, each contributing one subdivision vertex, so $|V(H)|=n+3n/2=5n/2$. Let $D$ be a PDS of $H$, and set $D_V=D\cap V(X)$ and $D_E=\{e\in E(X):s_e\in D\}$. Write $p=|D_V|$ and $q=|D_E|$, so $|D|=p+q$.

If $p=n$, then $|D|\ge n\ge (n+2)/4$, since a simple cubic graph has $n\ge 4$. Assume now that $p<n$, and define the subgraph $R$ of $X$ by
\[
V(R)=V(X)\setminus D_V,\qquad E(R)=\{uv\in E(X)\setminus D_E:u,v\notin D_V\}.
\]
Since $p<n$, the graph $R$ is nonempty. We claim that $R$ is a forest. Indeed, if $R$ contained a cycle $Q$, then $F_Q=\{s_e:e\in E(Q)\}$ would be a fort of $H$ by Observation~\ref{obs:cycle-fort}. Since each $s_e\in F_Q$ is adjacent precisely to the endpoints of $e$, we have $N_H[F_Q]=V(Q)\cup F_Q$. Since $Q$ is a subgraph of $R$, we have $V(Q)\cap D=V(Q)\cap D_V=\varnothing$, and $E(Q)\cap D_E=\varnothing$ implies $F_Q\cap D=\varnothing$. Thus $N_H[F_Q]\cap D=\varnothing$, contradicting Lemma~\ref{lem:fort}.

Because $R$ is a forest on $n-p\ge 1$ vertices, we have $|E(R)|\le n-p-1$. On the other hand, every edge in $E(X)\setminus E(R)$ either has an endpoint in $D_V$ or belongs to $D_E$. Since $X$ is cubic, at most $3p$ edges are incident with vertices of $D_V$. Including the $q$ edges in $D_E$ gives $|E(X)\setminus E(R)|\le 3p+q$. As $|E(X)|=3n/2$, we obtain
\[
\frac{3n}{2}-3p-q\le |E(X)|-|E(X)\setminus E(R)|=|E(R)|\le n-p-1.
\]
Rearranging yields $2p+q\ge n/2+1$, and therefore
\[
2|D|=2p+2q\ge 2p+q\ge \frac{n}{2}+1.
\]
In either case, $|D|\ge (n+2)/4$. Since $D$ was an arbitrary PDS of $H$ and $|D|$ is an integer, we conclude that $\gp(H)\ge \lceil(n+2)/4\rceil$.
\end{proof}

To obtain connected cubic graphs of arbitrarily large girth, we use the following cubic case of the Erd\H{o}s--Sachs theorem.

\begin{theorem}[Erd\H{o}s--Sachs~{\cite{Paul1963}}]\label{thm:erdos-sachs}
For every integer $g\geq3$, there exists a connected cubic graph of girth $g$.
\end{theorem}

Applying the construction of Section~\ref{sec:gadget} to the subdivisions of these cubic graphs gives the following strengthening of Theorem~\ref{thm:main}.

\begin{theorem}
For every integer $t\geq3$, there exist connected bipartite graphs $G_t$ and $H_t$ with $\Delta(H_t)=3$ such that
\[
\gp(G_t)=t,\qquad \gp(H_t)\ge\left\lceil\frac{t+2}{4}\right\rceil,\qquad 0<\frac{\gp(G_t\cart H_t)}{\gp(G_t)\gp(H_t)}<\frac{20}{t}.
\]
In particular, $c_P=0$.
\end{theorem}
\begin{proof}
Fix an integer $t\geq3$. By Theorem~\ref{thm:erdos-sachs}, there exists a connected cubic graph $X_t$ of girth $t$. Let $n_t=|V(X_t)|$; since $X_t$ contains a cycle of length $t$, we have $n_t\geq t$. Set $H_t=\Sub(X_t)$. Then $H_t$ is connected and bipartite with $\Delta(H_t)=3$. Since $X_t$ is cubic, $\delta(X_t)=3$, so Lemma~\ref{lem:girth-fort} gives $\spark(H_t)=t$. Thus $k=t-1$ satisfies $1\le k<\spark(H_t)\le |V(H_t)|$, and the construction in Section~\ref{sec:gadget} applies to $H_t$ and $k$ to yield a connected bipartite graph $G_t=G(H_t,t-1)$.

By Lemma~\ref{lem:sub-lower}, $|V(H_t)|=5n_t/2$ and
\[
\gp(H_t)\ge\left\lceil\frac{n_t+2}{4}\right\rceil\ge\left\lceil\frac{t+2}{4}\right\rceil.
\]
Propositions~\ref{prop:unique} and~\ref{prop:product} then give $\gp(G_t)=k+1=t$ and $\gp(G_t\cart H_t)\le 2|V(H_t)|=5n_t$. Combining these bounds with $\gp(H_t)\ge (n_t+2)/4$, and noting that all three graphs are nonempty, we obtain
\[
0<\frac{\gp(G_t\cart H_t)}{\gp(G_t)\gp(H_t)}\le\frac{5n_t}{t(n_t+2)/4}=\frac{20n_t}{t(n_t+2)}<\frac{20}{t}.
\]
As $t\to\infty$, both $\gp(G_t)=t$ and $\gp(H_t)\ge\lceil(t+2)/4\rceil$ grow without bound. Since every pair of connected graphs has a positive product ratio and $20/t\to0$ as $t\to\infty$, it follows that $c_P=0$.
\end{proof}

\paragraph*{Declaration of generative AI and AI-assisted technologies in the manuscript preparation process.} During the preparation of this manuscript, the authors used GPT-6 Astra and Gemini 4 Neon to assist in discussing proof strategies and improving exposition. The authors reviewed and edited the manuscript, verified the mathematical arguments, and take full responsibility for the published article.

\paragraph*{Declaration of competing interest.} The authors declare that they have no known competing financial interests or personal relationships that could have appeared to influence the work reported in this paper.

\paragraph*{Acknowledgements.} This research was supported in part by the National Natural Science Foundation of China under grant numbers 12331014 and 12601619, the Science and Technology Commission of Shanghai Municipality under grant number 22DZ2229014, and the Fundamental Research Funds for the Central Universities.

\paragraph*{Data availability.} This manuscript has no associated data.

\bibliographystyle{elsarticle-num-alpha-link}

\bibliography{ref}

\end{document}